\documentclass[11pt,a4paper]{article}
\usepackage[margin=24mm,top=21mm,bottom=23mm,footskip=11mm]{geometry}
\usepackage{amsmath,amssymb,amsthm,booktabs,graphicx}
\usepackage[hidelinks]{hyperref}
\hypersetup{
 pdftitle={A New Generating Function for Hermite Polynomials, Part II: Contour Inversion, Optimal Truncation and a Perturbed Harmonic Oscillator},
 pdfauthor={Manouchehr Amiri},
 pdfkeywords={Hermite polynomials, incomplete gamma function, Borel summation, asymptotic expansion, quantum harmonic oscillator}}
\newtheorem{theorem}{Theorem}
\newtheorem{proposition}[theorem]{Proposition}

\newcommand{\He}{H^{\mathrm e}}
\newcommand{\dd}{\,\mathrm{d}}
\newcommand{\E}{\mathbb E}
\newcommand{\RR}{\mathbb R}
\newcommand{\CC}{\mathbb C}
\newcommand{\abs}[1]{\lvert #1\rvert}
\begin{document}
\setlength{\abovedisplayskip}{7pt plus 2pt minus 2pt}
\setlength{\belowdisplayskip}{7pt plus 2pt minus 2pt}
\setlength{\abovedisplayshortskip}{4pt plus 2pt minus 1pt}
\setlength{\belowdisplayshortskip}{5pt plus 2pt minus 1pt}
\begin{center}
  {\LARGE\bfseries A New Generating Function\\[2pt]for Hermite Polynomials, Part II\par}
  \vspace{7pt}
  {\large Contour Integral, Optimal Truncation and a Perturbed Harmonic Oscillator\par}
 
  \vspace{11pt}
  {\large Manouchehr Amiri\par}
  \vspace{5pt}
  {\normalsize Independent Researcher\par}
  \vspace{3pt}
  {\small
  \href{mailto:yourname@example.com}
  {\nolinkurl{manoamiri@gmail.com}}\par}
\end{center}
\begin{abstract}
We recover the coefficients of the divergent factorial-free Hermite series
from its upper incomplete gamma representation by a limiting contour
integral with an explicit first-order error. On the diagonal \(x=t\), cancellation
of consecutive terms improves the order at each fixed even degree by two
powers of \(t\). We also study degrees \(N\) of order \(t^{-2}\). In a specified
window the minimizing index is even and lies within \(1+O(t^2)\) of
\(t^{-2}-\sin(1)/(\sin(1)-\cos(1))\). The minimum error is asymptotic to
\((\sin(1)-\cos(1))e^{-1/(2t^2)}/\sqrt{2}\).
Finally, derivatives of the same summed function determine the matrix
elements of a Lorentzian perturbation of a quantum harmonic oscillator.
A sum rule yields an asymptotically sharp upper bound for the
omitted second-order energy contributions.
\end{abstract}


\section{Introduction}

In our previous paper, \emph{A New Generating Function for
Hermite Polynomials}~\cite{Amiri}, we presented a factorial-free
generating function for Hermite polynomials and established its
connection with the upper incomplete gamma function.
In the present article, we extend this investigation by examining
the analytical and asymptotic properties of the proposed generating
function and exploring its applications in probability theory
and quantum mechanics.

In particular, we establish its Borel--Laplace interpretation,
refine the previously derived contour integral representation,
and investigate the optimal truncation of its asymptotic expansion.
We further demonstrate its application to the calculation of
matrix elements and energy corrections of a perturbed quantum
harmonic oscillator.

We begin by recalling the classical generating function and the
factorial-free generating series for the probabilists'
Hermite polynomials.
\begin{equation}
 \Phi_x(s)=e^{xs-s^2/2}
  =\sum_{n=0}^{\infty}\He_n(x)\frac{s^n}{n!},
 \qquad
 \widehat g(x,t)=\sum_{n\ge0}\He_n(x)t^n .
 \label{eq:formal}
\end{equation}
Here \(\He_n\) are the probabilists' Hermite polynomials \cite[Eq.~18.12.16]{DLMF}.
Dividing the formal coefficient of degree \(n\) by \(n!\) gives the
Borel transform \(\Phi_x\).

Our starting point is the real Borel--Laplace integral \cite{Borel}
\begin{equation}
  g(x,t)=\int_0^\infty e^{-u}\Phi_x(tu)\dd u .
  \label{eq:laplace}
\end{equation}
 Substituting \(x/\sqrt{2}\) for his polynomial argument and
\(t/\sqrt{2}\) for his series parameter gives \eqref{eq:laplace}. For \(t>0\), \(g(x,t)=t^{-1}M(t^{-1}-x)\),
where \(M(b)=\int_0^\infty e^{-bs-s^2/2}\dd s\) is the Gaussian Mills
ratio. Buri\'c, Elezovi\'c and Mihokovi\'c \cite{BEM} study the shifted
Mills expansion with Hermite coefficients. We examine the coupled limit
\(x=t\downarrow0\), allowing the truncation index to grow.

\medskip
\noindent\textbf{A delayed Gaussian.}
Let \(\phi(x)=e^{-x^2/2}/\sqrt{2\pi}\). A standard normal variable plus
an independent exponential delay of mean \(t>0\) has the exponentially
modified Gaussian density \cite{Golubev}
\[
 p_t(x)=\int_0^\infty e^{-u}\phi(x-tu)\dd u=\phi(x)g(x,t).
\]
For \(P_N=\sum_{j=0}^N\He_j(x)t^j\), set \(k=N+1\). Taylor's integral remainder yields
\begin{equation}
 \|p_t-\phi P_N\|_1
 \le \int_0^\infty e^{-u}\frac{(tu)^k}{k!}\|\phi^{(k)}\|_1\dd u
 \le t^k\sqrt{k!}.
 \label{eq:L1}
\end{equation}
Here translation preserves the \(L^1\) norm,
\(\phi^{(k)}=(-1)^k\He_k\phi\), and Cauchy--Schwarz inequality gives
\(\int_{\RR}|\He_k|\phi\le\sqrt{k!}\). Successive bounds have ratio
\(t\sqrt{N+2}\). This already suggests a degree near \(t^{-2}\) for small \(t\).

\section{Summation and the limiting contour}\label{sec:contour}

For each fixed \(x\in\CC\), convergence of \(\widehat g\) at a nonzero
point would imply \(|\He_n(x)|\le AB^n\) for suitable \(A,B>0\). Then
\(\abs{\Phi_x(iy)}\le Ae^{B|y|}\), contradicting
\(\abs{\Phi_x(iy)}=\exp(y^2/2-y\operatorname{Im}x)\) as \(y\to+\infty\).
Thus the restrictions in \cite[Theorem~1]{Amiri} cannot give ordinary
convergence. For real \(x,t\), \(t\ne0\) and \(1-xt>0\), completing
the square in \eqref{eq:laplace} gives the interpretation of \cite[Eq.~(16)]{Amiri}.
\begin{equation}
 g(x,t)=\frac{e^{q^2}\Gamma(1/2,q^2)}{\sqrt{2}\,|t|},
 \qquad q=\frac{1-xt}{\sqrt{2}\,|t|}.
 \label{eq:gamma}
\end{equation}
Here \(\Gamma(\alpha,z)=\int_z^\infty v^{\alpha-1}e^{-v}\dd v\) for
\(z>0\). For real \(t\to0\) and integer \(N\ge0\),
\begin{equation}
 g(x,t)=P_N(x,t)+O_{K,N}(|t|^{N+1}),\qquad
 P_N(x,t)=\sum_{j=0}^N\He_j(x)t^j,\quad x\in K ,
 \label{eq:asymp}
\end{equation}
uniformly on any compact \(K\subset\CC\). Indeed, each derivative of
\(\Phi_x\) in its argument is bounded on \(\RR\), uniformly for \(x\in K\).
Apply Taylor's theorem inside \eqref{eq:laplace} and use
\(\int_0^\infty e^{-u}u^j\dd u=j!\).

The condition \(1-xt>0\) selects a real branch in \eqref{eq:gamma}.
The integral \eqref{eq:laplace} itself exists for every real \(x,t\).

For a complex contour we specify the continuation from \(t>0\). Define
\begin{equation}
 F(q)=\bigl[e^{q^2}\Gamma(\tfrac12,q^2)\bigr]_+
   :=2\int_0^\infty e^{-s^2-2qs}\dd s,\qquad
 g_+(x,z)=\frac{1}{\sqrt{2}\,z}F\!\left(\frac{1-xz}{\sqrt{2}\,z}\right).
 \label{eq:cont}
\end{equation}
The integral converges locally uniformly in \(q\), so \(F\) is entire.
For \(q>0\), the substitution \(v=(q+s)^2\) gives the upper incomplete
gamma expression. This continuation uses \(q\) as variable and avoids
any assumption that the principal square root of \(q^2\) equals \(q\).
For \(z=h>0\), \(s=hu/\sqrt{2}\) gives \(g_+(x,h)=g(x,h)\).
The origin is an essential singularity of \(g_+\). A pole is excluded by
the limit \(1\) along the positive ray, and removability would contradict
\eqref{eq:asymp} and the zero radius of \(\widehat g\).

\begin{theorem}[Limiting contour]\label{thm:contour}
For \(x\in\CC\), integer \(n\ge0\), \(0<\lambda<1\) and \(h>0\), take all circles
counterclockwise. Then
\begin{equation}
 \boxed{\displaystyle
 \He_n(x)=-\frac{1}{2\pi i}\lim_{h\downarrow0}
   \oint_{|z|=\lambda h}\frac{g_+(x,z)}{(z-h)^{n+1}}\dd z .}
 \label{eq:limiting}
\end{equation}
More precisely, for fixed \(x,n\),
\begin{equation}
 -\frac{1}{2\pi i}\oint_{|z|=\lambda h}
       \frac{g_+(x,z)}{(z-h)^{n+1}}\dd z
  =\He_n(x)+(n+1)h\He_{n+1}(x)+O_{x,n}(h^2).
 \label{eq:contourrate}
\end{equation}
\end{theorem}
\begin{proof}
Differentiation in \eqref{eq:laplace} gives
\[
 \frac{\partial_z^n g_+(x,h)}{n!}
 =\frac{1}{n!}\int_0^\infty e^{-u}u^n\Phi_x^{(n)}(hu)\dd u .
\]
The bounded derivatives used in \eqref{eq:asymp} justify differentiation
and Taylor expansion under the integral. The constant and linear terms
are \(\He_n(x)\) and \((n+1)h\He_{n+1}(x)\), by the moments \(n!\) and
\((n+1)!\). The integrated remainder is \(O_{x,n}(h^2)\).
For \(R>h\), Cauchy's formula in the annulus \(\lambda h<|z|<R\) gives
\[
 \frac{\partial_z^n g_+(x,h)}{n!}=
 \frac{1}{2\pi i}\left(\oint_{|z|=R}-\oint_{|z|=\lambda h}\right)
   \frac{g_+(x,z)}{(z-h)^{n+1}}\dd z .
\]
The outer integral vanishes since it is unchanged on enlarging \(R\)
and \(g_+(x,z)=O_x(|z|^{-1})\) at infinity. This proves
\eqref{eq:contourrate} and consequently \eqref{eq:limiting}.
\end{proof}

\noindent\textbf{Relation to the original contour.}
Theorem~\ref{thm:contour} replaces the fixed-contour step in original paper
\cite[Theorem~3, Eq.~(64)]{Amiri}. Taking \(\lambda=1/2\) gives the inner
circle \(C_{h/2}\). For each \(h>0\), the ordinary Cauchy circle
\(|z-h|=h/2\) encloses \(h\) and excludes zero. Its integral equals
the negative of the integral on \(C_{h/2}\). Setting
\(h=0\) on a fixed circle gives
\[
  \frac{1}{2\pi i}\oint_{|z|=R}\frac{g_+(x,z)}{z^{n+1}}\dd z=0
\]
by deformation to infinity, even for \(n=0\). The limit in
\eqref{eq:limiting} must therefore follow the integration. This argument
concerns the one-variable formula.

\section{Cancellation at fixed degree}\label{sec:fixed}

Write \(R_N=g-P_N\) and \(E_N=|R_N|\). To compare the two series,
let \(Q_N(x,t)=\sum_{j=0}^N\He_j(x)t^j/j!\) and
\(U_N(x,t)=\Phi_x(t)-Q_N(x,t)\). The errors refer to different
targets. For real \(x,t\), adding a term \(v=\He_{N+1}(x)t^{N+1}\)
increases the first error exactly when \(v(v-2R_N)>0\).
The same test holds for two terms with \(v=P_{N+2}-P_N\).

\begin{proposition}\label{prop:diag}
For each fixed integer \(m\ge0\), as \(t\downarrow0\),
\begin{align}
 R_{2m}(t,t)&=(-1)^m\frac{(2m+3)!!}{3}\,t^{2m+4}+O_m(t^{2m+6}),\label{eq:even}\\
 R_{2m+1}(t,t)&=(-1)^{m+1}(2m+1)!!\,t^{2m+2}+O_m(t^{2m+4}),\label{eq:odd}\\
 U_{2m}(t,t)&=\frac{(-1)^m}{2^m m!}\frac{2m+1}{2m+2}\,t^{2m+2}
                    +O_m(t^{2m+4}).\label{eq:classic}
\end{align}
\end{proposition}

\begin{proof}
Use \eqref{eq:asymp} through degree \(2m+5\), with \(x=t\).
Comparing coefficients in \eqref{eq:formal} gives
\begin{align*}
 \He_{2j+1}(t)t^{2j+1}
  &=(-1)^j(2j+1)!!\,t^{2j+2}\bigl(1-jt^2/3+O_j(t^4)\bigr),\\
 \He_{2j+2}(t)t^{2j+2}
  &=(-1)^{j+1}(2j+1)!!\,t^{2j+2}
                 \bigl(1-(j+1)t^2+O_j(t^4)\bigr).
\end{align*}
For \(j=m\) the terms of order \(t^{2m+2}\) cancel. Their sum has
coefficient \((-1)^m(2m+1)!!(1+2m/3)\) at order \(t^{2m+4}\).
At \(j=m+1\) the leading terms cancel again. This proves \eqref{eq:even}.
Subtracting the first omitted term proves \eqref{eq:odd}.
For \eqref{eq:classic}, divide the two terms at \(j=m\) by their
respective factorials and add their leading coefficients.
\end{proof}

In particular \(g(t,t)-1=t^4+O(t^6)\), whereas
\(\Phi_t(t)-1=t^2/2+O(t^4)\). More generally, for fixed real \(c\),
\[
 g(ct,t)-1=(c-1)t^2+O_c(t^4),\qquad
 \Phi_{ct}(t)-1=(c-1/2)t^2+O_c(t^4).
\]
Thus for sufficiently small \(t>0\), the constant approximation \(1\)
is more accurate for \(g\) if \(c>3/4\) and for \(\Phi\) if \(c<3/4\).
Near \(c=3/4\) the two signed remainders have opposite signs.
The equality of their magnitudes reduces to \(g(ct,t)+\Phi_{ct}(t)=2\).
Both functions increase strictly with \(c\), so there is a unique
local crossing. Expanding one more order gives
\[
 c_*(t)=\frac34-\frac{43}{64}t^2+O(t^4).
\]
Indeed the \(t^4\) coefficient of the sum is
\(c^2-3c+3+(c-1/2)^2/2\), which is \(43/32\) at \(c=3/4\).
For \(t=0.1\), the crossing is near \(x=0.074355615\).

For fixed \(m\) on the diagonal, the two ratios
\[
 \frac{E_{2m+2}}{E_{2m}}\sim(2m+5)t^2,\qquad
 \frac{E_{2m}}{|U_{2m}|}\sim\frac{(2m+2)!(2m+3)}{3(2m+1)}\,t^2
\]
quantify the effect of pairing and the comparison with the classical sum.

\section{The turning point when the degree grows}\label{sec:window}

For real \(x,t\) with \(xt<1\), let \(Y\) be standard normal and put
\(Z=t(x+iY)\). The Gaussian characteristic function and \eqref{eq:laplace}
give the exact identities
\begin{equation}
 \He_n(x)=\E(x+iY)^n,\qquad
 g(x,t)=\E\frac{1}{1-Z},\qquad R_N(x,t)=\E\frac{Z^{N+1}}{1-Z}.
 \label{eq:exact}
\end{equation}
The first identity follows from \(\E e^{s(x+iY)}=\Phi_x(s)\).
For the second, interchange expectation and integration using
\(\int_0^\infty e^{-(1-xt)u}\dd u<\infty\). Finite geometric division
then gives the third. No infinite geometric series is used.

For \(t>0\), consider the pairs of consecutive indices in
\[
 \mathcal W_t=\bigcup_{\substack{n\ {\mathrm{even}}\\1/2\le nt^2\le2}}\{n,n+1\}.
\]
The fixed-degree estimates in Section~\ref{sec:fixed} do not justify substituting
\(n\) of size \(t^{-2}\). We obtain a uniform estimate on \(\mathcal W_t\).
Restricting the range matters because Hermite coefficients can oscillate.

\begin{theorem}\label{thm:window}
On the diagonal \(x=t\), let \(N_*(t)\) minimize \(E_N(t,t)\)
over \(\mathcal W_t\). For all sufficiently small \(t>0\), every
such minimizer is even and satisfies
\begin{align}
 \left|N_*(t)-(t^{-2}-\kappa)\right|&\le 1+C t^2,\qquad
 \kappa=\frac{\sin 1}{\sin 1-\cos 1}=2.7940189\ldots ,
 \label{eq:index}\\
 E_{N_*}(t,t)&=\frac{\sin 1-\cos 1}{\sqrt{2}}\,
       e^{-1/(2t^2)}\bigl(1+O(t^2)\bigr) .
 \label{eq:minerror}
\end{align}
Here \(C\) is independent of \(t\). The even-index errors first decrease
and then increase in this range, with a possible tie at the minimum.
\end{theorem}

\begin{proof}
\textit{Step 1. Rescaling the Gaussian moment.}
For positive even \(n\), set \(r=t\sqrt n\) and
\(M_n=(n-1)!!\,t^n\). In \eqref{eq:exact} factor
\(Z^n=(itY)^n(1-it/Y)^n\) and use symmetry in \(Y\). Under the probability measure with
weight \(Y^n/\E Y^n\) relative to the standard normal law, the variable
\(w=Y^2/n\) has density
\[
 p_n(w)=\frac{w^{-1/2}(we^{-w})^{n/2}}{L_n},\qquad
 L_n=\Gamma((n+1)/2)(2/n)^{(n+1)/2},\qquad w>0.
\]
Write \(\E_n\) for expectation against this density. For \(j=1,2\),
\begin{align}
 R_{n+j-1}(t,t)&=(-1)^{n/2}M_n A_{j,n}(r),\qquad
 A_{j,n}(r)=\E_n f_{j,n}(w,r),\label{eq:scaled}\\
 f_{j,n}(w,r)&=\operatorname{Re}\left[
 \left(1-\frac{ir}{n\sqrt w}\right)^n
 \frac{(ir\sqrt w+r^2/n)^j}{1-ir\sqrt w-r^2/n}\right].\notag
\end{align}
At fixed \(w>0\), the limiting integrand is
\[
 f_j(w,r)=\operatorname{Re}\left[
 e^{-ir/\sqrt w}\frac{(ir\sqrt w)^j}{1-ir\sqrt w}\right].
\]
In particular let \(H(r)=f_1(1,r)\) and \(J(r)=f_2(1,r)\). Then
\begin{equation}
 H(r)=\frac{r(\sin r-r\cos r)}{1+r^2},\qquad
 J(r)=-\frac{r^2(\cos r+r\sin r)}{1+r^2}.
 \label{eq:HJ}
\end{equation}

\newpage
\noindent\textit{Step 2. Obtaining a uniform expansion.}
We show that for \(1/\sqrt{2}\le r\le\sqrt{2}\),
\begin{equation}
 A_{j,n}(r)=f_j(1,r)+\frac{C_j(r)}{n}+O(n^{-2}),
 \label{eq:uniform}
\end{equation}
with smooth \(C_j\). On \(1/2\le w\le3/2\), expansion of
\(n\log(1-ir/(n\sqrt w))\) and of the rational factor in
\eqref{eq:scaled} yields
\(f_{j,n}=f_j+n^{-1}d_j+O(n^{-2})\) uniformly, with smooth \(d_j\).
For example, writing \(z=ir\sqrt w\) and \(\psi_j(z)=z^j/(1-z)\), the coefficient is
\[
 d_j(w,r)=\operatorname{Re}\left[e^{-ir/\sqrt w}
       \left(\frac{r^2}{2w}\psi_j(z)+r^2 \psi_j'(z)\right)\right].
\]
The denominators stay bounded away from zero there for large \(n\).

We record why the endpoints of the integral cause no loss of uniformity.
For \(0<w<1/2\) the absolute value of the unnormalized integrand
is bounded by
\[
  C w^{-1/2}\bigl[(w+r^2/n^2)e^{-w}\bigr]^{n/2}.
\]
The bracket is bounded above by a constant strictly smaller than \(e^{-1}\)
for large \(n\). Since \(L_n\sim2\sqrt{\pi/n}\,e^{-n/2}\), this part
is exponentially small. For \(w>3/2\), the first factor inside the
real part in \eqref{eq:scaled} has modulus at most
\(\exp(r^2/(2nw))\). The remaining factor grows at most linearly in \(w\).
On this interval \((\log w-w)'\le-1/3\), and \(\log(3/2)-3/2<-1\).
The upper tail is therefore also exponentially small. Both tail estimates
hold for the polynomial terms introduced by Taylor expansion.

The density gives \(\E_n w^k=\prod_{\ell=0}^{k-1}(1+(2\ell+1)/n)\).
For \(v=w-1\) this implies
\[
 \E_n v=1/n,\qquad \E_n v^2=2/n+3/n^2,\qquad
 \E_n v^3=O(n^{-2}),\qquad \E_n v^4=O(n^{-2}).
\]
Taylor expansion in \(w\) about \(1\), through degree three for \(f_j\)
and degree one for \(d_j\), proves \eqref{eq:uniform} with
\(C_j(r)=(d_j+\partial_w f_j+\partial_w^2 f_j)(1,r)\).

\smallskip
\noindent\textit{Step 3. Comparing neighboring errors.}
On the stated interval \(H>0\), since \((\sin r-r\cos r)'=r\sin r>0\)
between \(0\) and \(\sqrt2\). Also \(-J>H\), since
\[
 2r\cos r+(r^2-1)\sin r>0.
\]
This is immediate for \(r\ge1\) in the interval. Below \(1\), use
\(2\cos r>1\) and \(\sin r\le r\). By compactness, each odd index in
\(\mathcal W_t\) is therefore worse than its even predecessor for small \(t\).

For adjacent even indices, put \(r'=r\sqrt{1+2/n}\).
The \(C_1/n\) terms in \eqref{eq:uniform} differ by \(O(n^{-2})\).
Since \(M_{n+2}/M_n=(n+1)t^2\), we have uniformly
\begin{equation}
 \frac{E_{n+2}}{E_n}
  =t^2\left[n+1+\frac{r H'(r)}{H(r)}+O(n^{-1})\right].
 \label{eq:ratio}
\end{equation}
The bracket increases by \(2+O(n^{-1})\) per step. The ratio goes
from near \(1/2\) to near \(2\). At the minimum, comparison with both
neighbors first gives \(N_*=t^{-2}+O(1)\), hence \(r=1+O(t^2)\).
Since \(H'(1)/H(1)=\kappa\), comparison at \(n=N_*-2\) and \(n=N_*\)
in \eqref{eq:ratio} gives, respectively,
\[
 N_*-1+\kappa+O(t^2)\le t^{-2}
   \le N_*+1+\kappa+O(t^2).
\]
This proves \eqref{eq:index}, including the possible tie.
Finally, Stirling's formula gives
\[
  M_n=\sqrt{2}\exp\!\left\{\frac{n}{2}(\log(nt^2)-1)\right\}
             \bigl(1+O(n^{-1})\bigr).
\]
For \(n=t^{-2}+O(1)\) the exponent is \(-1/(2t^2)+O(t^2)\).
Substitution in \eqref{eq:scaled} gives \eqref{eq:minerror}.
\end{proof}

Thus \(t^{-2}-\kappa\) can be rounded to the nearest even integer for
sufficiently small \(t\), except within \(O(t^2)\) of a midpoint, where
both candidates should be checked. Accidental cancellation outside
\(\mathcal W_t\) is not excluded by the theorem.

\newpage
\section{Numerical checks of the diagonal expansion}\label{sec:numeric}

At \(x=t=0.1\), the two targets are \(g=1.0000953303383\ldots\)
and \(\Phi_x(t)=1.0050125208594\ldots\). We count \(N+1\) retained terms
at the first index meeting the specified absolute tolerance. The counts
measure accuracy for each separate target. They do not measure execution time.

\begin{center}
\refstepcounter{table}\label{tab:counts}
\small
\textbf{Table \thetable.} Terms needed at \(x=t=0.1\), including the constant.\\[5pt]
\begin{tabular*}{.90\linewidth}{@{\extracolsep{\fill}}lrrrrrr@{}}
 \toprule
 Absolute tolerance & \(10^{-4}\)&\(10^{-5}\)&\(10^{-6}\)&\(10^{-7}\)&\(10^{-8}\)&\(10^{-12}\)\\
 \midrule
 Factorial-free \(P_N\) &1&3&5&7&9&19\\
 Classical \(Q_N\) &3&5&5&6&7&9\\
 \bottomrule
\end{tabular*}
\end{center}
The first switch in favor of the classical sum occurs just below
\mbox{\(E_4\approx3.20338\times10^{-7}\)}. For
\(|U_4|\le\delta<E_4\), where \(|U_4|\approx1.03776068\times10^{-7}\),
\(P_N\) needs seven terms and \(Q_N\) needs five. Although \(E_1>E_0\),
the errors at even indices decrease strictly through \(N=98\) and then
increase strictly through \(N=300\). The odd-index minimum in that scan
occurs at \(N=99\).

\begin{center}
\small
\textbf{Selected absolute errors at \(x=t=0.1\)}\\[5pt]
\begin{tabular}{@{}rcc@{}}
 \toprule
 \(N\) & \(E_N=|g-P_N|\) & \(|U_N|=|\Phi_x(t)-Q_N|\)\\
 \midrule
 0& \(9.53303\times10^{-5}\) & \(5.01252\times10^{-3}\)\\
 2& \(4.66966\times10^{-6}\) & \(3.74791\times10^{-5}\)\\
 4& \(3.20338\times10^{-7}\) & \(1.03776\times10^{-7}\)\\
 6& \(2.82627\times10^{-8}\) & \(1.81017\times10^{-10}\)\\
 8& \(3.04859\times10^{-9}\) & \(2.31971\times10^{-13}\)\\
 \bottomrule
\end{tabular}
\end{center}
The change in the even-index errors at the bottom of the scan is small.
At \(N=96,98,100\), the respective values of \(10^{23}E_N\) are
\(4.12477,4.11653,4.19006\).

\begin{center}
\refstepcounter{table}\label{tab:turn}
\small
\textbf{Table \thetable.} Smallest errors over finite scans and the prediction of
Theorem~\ref{thm:window}.\\[4pt]
\begin{tabular*}{.97\linewidth}{@{\extracolsep{\fill}}cccccc@{}}
\toprule
 \(x=t\) & Last \(N\) & \(t^{-2}-\kappa\) & Best \(N\) & Smallest \(E_N\) &
 Leading term in \eqref{eq:minerror}\\
\midrule
 \(0.20\)&300&22.206&22 &\(7.96056\times10^{-7}\)&\(7.93622\times10^{-7}\)\\
 \(0.15\)&300&41.650&42 &\(4.76716\times10^{-11}\)&\(4.75671\times10^{-11}\)\\
 \(0.10\)&300&97.206&98 &\(4.11653\times10^{-23}\)&\(4.10744\times10^{-23}\)\\
 \(0.05\)&1000&397.206&398 &\(2.94874\times10^{-88}\)&\(2.94712\times10^{-88}\)\\
\bottomrule
\end{tabular*}
\end{center}

\paragraph{Rational enclosures.}
For \(b=t^{-1}-x>0\), write \(I_k(b)=\int_0^\infty s^k e^{-bs-s^2/2}\dd s\).
Integration by parts gives
\begin{equation}
 \rho_k(b)=\frac{I_k(b)}{I_{k-1}(b)}=\frac{k}{b+\rho_{k+1}(b)},\quad
 g(x,t)=\frac{1}{t(b+\rho_1(b))}.
 \label{eq:cf}
\end{equation}
Starting with \(0<\rho_{160}<160/b\), we propagate the two rational endpoints
backwards, reversing their order at each step. The Hermite recurrence gives
the partial sums exactly for rational \(x,t\). We enclose \(e^z\), with
\(z=xt-t^2/2\ge0\) in these tests, by adding to its degree-48 Taylor
sum a tail between zero and \(z^{49}/[49!(1-z/50)]\).
At \(t=0.1\) the resulting bracket for the one-term crossing is
\[
  0.0743556149686 < x_* < 0.0743556149688 .
\]

\newpage
\section{An oscillator with a Lorentzian perturbation}\label{sec:oscillator}

The truncation index now counts excited states in a convergent spectral sum.
We use the exact function \(g\) at positive \(t\), even when its power
series would give a poor approximation. Consider the Hamiltonian
\begin{equation}
  H=\frac{P^2}{2M}+\frac{M\omega^2Q^2}{2}+
         \frac{V_0}{1+(Q/L)^2},\qquad M,\omega,L>0,\quad V_0\in\mathbb R .
  \label{eq:H}
\end{equation}
The half-width \(L\) is the distance at which the perturbation equals \(V_0/2\).
In the position representation, write \(q\) for the position coordinate and define
\begin{equation}
  \sigma=\sqrt{\frac{\hbar}{2M\omega}},\qquad
  y=\frac{q}{\sigma},\qquad t=\frac{\sigma}{L},\qquad a=\frac1t,\qquad
  W_a(y)=\frac{a^2}{a^2+y^2}.
  \label{eq:scales}
\end{equation}
Here \(\sigma\) is the ground-state position uncertainty and the perturbation
acts by multiplication by \(V_0W_a(y)\). The unperturbed ground-state
density in \(y\) is \(\phi(y)=e^{-y^2/2}/\sqrt{2\pi}\). We use the real
oscillator wavefunctions \(\phi(y)^{1/2}\He_n(y)/\sqrt{n!}\), where
\(\He_n\) are the probabilists' Hermite polynomials.

The nonpolynomial oscillator in \cite{Bessis} contains this potential family
up to a change in coupling and an additive constant, since
\(y^2/(1+\eta y^2)=[1-(1+\eta y^2)^{-1}]/\eta\) for \(\eta>0\).
Bessis and Bessis derived analytical matrix elements in a scaled basis.
Here one derivative of \(g\) generates the entries above and on the diagonal
of each column in the unperturbed basis.

For \(t>0\) and \(x<a\), \eqref{eq:laplace} gives \(g(x,t)=a I_0(a-x)\).
Differentiating in \(x\) under the Gaussian integral gives
\begin{equation}
 D_n(t)=\left.\partial_x^n g(x,t)\right|_{x=0}
       =a I_n(a),\qquad D_0(t)=\frac{a}{\sqrt{2}}e^{a^2/2}
                           \Gamma(\tfrac12,a^2/2).
 \label{eq:D}
\end{equation}
The Gaussian factor dominates every fixed derivative locally uniformly in
\(x\). Integration by parts gives
\begin{equation}
 D_1=a(1-D_0),\qquad D_{n+1}=nD_{n-1}-aD_n,\quad n\ge1 .
 \label{eq:rec}
\end{equation}

\begin{theorem}\label{thm:matrix}
Let \(W_{mn}=\langle m|W_a|n\rangle\) in the real oscillator basis specified
above. For \(0\le m\le n\),
\begin{equation}
  W_{mn}=
  \frac{\operatorname{Re}\!\left[(-i)^n\He_m(ia)\right]}{\sqrt{m!\,n!}}\,
  D_n(t).
  \label{eq:matrix}
\end{equation}
The other entries follow from \(W_{nm}=W_{mn}\).
\end{theorem}

\begin{proof}
Write \(Y\) for a standard normal random variable. The function \(W_a(y)\)
equals \(a\,\operatorname{Im}(y-ia)^{-1}\). The polynomial
\((\He_m(y)-\He_m(ia))/(y-ia)\) has degree less than \(n\) when
\(1\le m\le n\), and its numerator vanishes for \(m=0\).
Orthogonality therefore gives
\[
  \E\frac{\He_m(Y)\He_n(Y)}{Y-ia}
    =\He_m(ia)\,\E\frac{\He_n(Y)}{Y-ia}.
\]
Now \((y-ia)^{-1}=i\int_0^\infty e^{-as-iys}\dd s\), and the classical
generating function gives
\(\E[\He_n(Y)e^{-isY}]=(-is)^n e^{-s^2/2}\).
The integral of the absolute value is bounded by \(\E|\He_n(Y)|/a\).
Interchanging expectation and integration gives
\(\E[\He_n(Y)/(Y-ia)]=i(-i)^nD_n/a\). Taking the imaginary part and
inserting the normalization of the two states gives \eqref{eq:matrix}.
\end{proof}

In particular \(W_{00}=D_0\), also obtained by taking the real part of
\eqref{eq:exact} at \(x=0\). Parity gives \(W_{mn}=0\) when \(m+n\) is
odd. The couplings to the ground state are
\begin{equation}
  W_{2k,0}=\frac{(-1)^kD_{2k}(t)}{\sqrt{(2k)!}},
  \qquad W_{2k+1,0}=0 .
  \label{eq:groundcolumn}
\end{equation}

\newpage
\section{Ground-state energy and a computable truncation bound}

Put \(\epsilon=V_0/(\hbar\omega)\). Since \(W_a\) is bounded and the
unperturbed ground state is simple and isolated, nondegenerate perturbation
theory \cite[Chap.~VII]{Kato} at fixed \(t\) gives
\begin{equation}
  \frac{\mathcal E_0(V_0)}{\hbar\omega}
    =\frac12+\epsilon D_0(t)-\epsilon^2 S(t)+O_t(\epsilon^3),
  \qquad
  S(t)=\sum_{k=1}^\infty \frac{b_{2k}(t)^2}{2k},\quad
  b_n(t)=\frac{D_n(t)}{\sqrt{n!}} .
  \label{eq:energy}
\end{equation}
The denominator \(2k\) is the excitation energy of level \(2k\) in units of
\(\hbar\omega\). Write \(S_K(t)\) for the sum through \(k=K\).

\begin{theorem}\label{thm:bound}
For every \(t>0\) and integer \(K\ge0\), put
\begin{equation}
  A(t)=\frac{a^2+(1-a^2)D_0(t)}{2}, \qquad
  B_K(t)=\frac{A(t)-\sum_{k=0}^K b_{2k}(t)^2}{2K+2}.
  \label{eq:bound}
\end{equation}
Then \(0\le S(t)-S_K(t)\le B_K(t)\).
\end{theorem}

\begin{proof}
Completeness and \eqref{eq:groundcolumn} give
\(\sum_{k\ge0}b_{2k}^2=\E[W_a(Y)^2]\). A direct differentiation gives
\(W_a^2=W_a-(a/2)\partial_a W_a\). If \(F_0(a)=\E W_a(Y)=D_0(1/a)\),
equation \eqref{eq:D} and integration by parts yield
\(F_0'(a)=(a+a^{-1})F_0(a)-a\). Hence
\(\E W_a(Y)^2=F_0(a)-(a/2)F_0'(a)=A(t)\). Every omitted denominator in
\eqref{eq:energy} is at least \(2K+2\), which gives the stated bound.
\end{proof}

Stopping at \(B_K(t)\le\delta\) limits the absolute error in \(S(t)\) to
\(\delta\), or \(V_0^2\delta/(\hbar\omega)\) in the second-order energy.
Equation \eqref{eq:energy} separately displays the higher orders in the coupling.

\subsection*{Sharpness at a fixed width}

Boyd derived the Hermite coefficient asymptotic for a Gaussian times a
Lorentzian \cite[Eq.~(6.8) and Table~IV]{Boyd}. In his oscillator coordinate
\(z=y/\sqrt{2}\), our poles are at \(z=\pm ia/\sqrt{2}\). General strip
estimates appear in \cite{WangZhang}. We derive the coefficient asymptotic
from \eqref{eq:D} and use it to obtain the leading term for both the energy
tail and its bound.

\begin{theorem}\label{thm:sharp}
Fix \(a=1/t>0\) and set \(N=2K\). As \(K\to\infty\),
\begin{equation}
  S(t)-S_K(t)\ \sim\ B_K(t)\ \sim\
   \frac{a}{2}\sqrt{\frac{\pi}{2}}\,e^{a^2/2}
       \frac{e^{-2a\sqrt{N}}}{N}.
  \label{eq:sharp}
\end{equation}
\end{theorem}

\begin{proof}
In \eqref{eq:D} set \(s=\sqrt n+u\) and factor out
\(a\,n^{n/2}e^{-n/2-a\sqrt n}\). The remaining integrand, extended by zero
to \(u\le-\sqrt n\), is
\[
  \exp\!\left(n\left[\log(1+u/\sqrt n)-u/\sqrt n\right]
                 -u^2/2-au\right).
\]
It converges pointwise to \(e^{-u^2-au}\) and is bounded by the integrable
function \(e^{-u^2/2-au}\). Dominated convergence gives the limiting integral
\(\sqrt\pi\,e^{a^2/4}\). By Stirling's formula,
\[
  b_n(t)\sim C_a\,n^{-1/4}e^{-a\sqrt n},\qquad
  C_a=a(\pi/2)^{1/4}e^{a^2/4}.
\]
For \(p=1/2\) and \(p=3/2\), monotone integral comparison on the even
integers gives
\[
  \sum_{\substack{n>N\\ n\ \mathrm{even}}} n^{-p}e^{-2a\sqrt n}
  \sim \frac12\int_N^\infty x^{-p}e^{-2a\sqrt x}\dd x
  \sim \frac{N^{1/2-p}}{2a}\,e^{-2a\sqrt N}.
\]
The last equivalence follows by setting \(x=v^2\). The first rectangle in
the integral comparison is smaller than the integral by a factor
\(O_a(N^{-1/2})\). Taking \(p=3/2\) gives the energy tail. Taking \(p=1/2\)
gives the omitted squared matrix elements in \eqref{eq:bound}.
Division by \(N+2\) gives the same leading term. Substituting \(C_a^2/(2a)\)
proves \eqref{eq:sharp}.
\end{proof}

\newpage
\section{Choice of basis size and independent verification}\label{sec:basis}

Table~\ref{tab:widths} compares three perturbation widths. The tolerance
\(10^{-6}\) applies to \(S(t)\), and \(K\) counts positive even excited
states \(2,4,\dots,2K\). The last column gives the first \(K\) at which the
finite bound certifies that tolerance.

\begin{center}
  \begin{minipage}{0.95\linewidth}
    \refstepcounter{table}\label{tab:widths}
    \centering\small
    \textbf{Table \thetable.}\quad Second-order coefficient and truncation bound.\\[5pt]
    \begin{tabular}{@{}ccccc@{}}
      \toprule
      \(t=\sigma/L\) & \(S_{10}(t)\) & \(S(t)\) & \(B_{10}(t)\) &
      \(K\) for \(10^{-6}\)\\
      \midrule
      \(1/2\) & 0.0120821053 & 0.0120821082 & \(3.07\times10^{-9}\) & 5\\
      \(1\)   & 0.0286584804 & 0.0286621879 & \(4.28\times10^{-6}\) & 14\\
      \(2\)   & 0.0306886235 & 0.0308059658 & \(1.56\times10^{-4}\) & 36\\
      \bottomrule
    \end{tabular}
  \end{minipage}
\end{center}

We avoid subtracting nearly equal numbers in the forward recurrence
\eqref{eq:rec} by evaluating the positive ratios in \eqref{eq:cf}
at \(b=a\). In particular,
\[
 b_0=D_0=\frac{a}{a+\rho_1(a)},\qquad
 b_n^2=b_{n-1}^2\frac{\rho_n(a)^2}{n}.
\]
We start with \(0<\rho_J(a)<J/a\), \(J=16384\), and use a grid of
spacing \(10^{-60}\), rounding the two endpoints outwards at each step.
The remaining sums use rational endpoints. We enclose \(S\) using
\([S_{300},S_{300}+B_{300}]\) and round the bounds \(B_{10}\) upward.
To certify the first \(K\), we also verify that the lower endpoints
of all preceding bounds exceed the tolerance.

An independent position-space check uses
\(\mathcal A u=-\phi^{-1}(\phi u')'\), whose orthonormal eigenfunctions in
\(L^2(\phi\dd y)\) are \(\He_n/\sqrt{n!}\) with eigenvalues \(n\).
For \(f=W_a-D_0(t)\), \eqref{eq:energy} gives
\(S=\langle f,\mathcal A^{-1}f\rangle\) on the mean-zero subspace. Integrating
\(-(\phi u')'=\phi f\) for \(u=\mathcal A^{-1}f\) and using evenness gives
\begin{equation}
  S(t)=\int_{\mathbb R}\phi(y)|u'(y)|^2\dd y
    =2\int_0^\infty \frac{1}{\phi(y)}
         \left(\int_y^\infty f(s)\phi(s)\dd s\right)^2\dd y .
  \label{eq:independent}
\end{equation}
For quadrature, dividing the inner integral by \(\phi(y)\) and setting
\(s=y+v\) gives \(\int_0^\infty f(y+v)e^{-yv-v^2/2}\dd v\).
This form avoids division by a small Gaussian density. Numerical integration
agrees with the three values of \(S\) to the precision displayed. In particular, at \(L=\sigma\) the
second-order shift is \(-0.0286621879\,V_0^2/(\hbar\omega)\) to the shown
precision. Reducing the half-width to \(L=\sigma/2\) increases the number of
even levels certified at the same tolerance from 14 to 36.

For \(L=\sigma\), the error after retaining ten even excited states is about
\(3.70747\times10^{-6}\), while \(B_{10}\) is about
\(4.27507\times10^{-6}\). The bound is obtained without solving the
position-space problem. It controls the coefficient of \(\epsilon^2\)
and leaves the higher-order perturbation error separate.

\section{Conclusions}

The limiting contour recovers coefficients of a divergent series through
the derivatives of its sum at positive arguments. At \(x=t\) cancellation
improves short even truncations, and a Gaussian moment calculation locates
the reversal of accuracy in a growing range of degrees. The oscillator uses
the same integral at \(x=0\). Its spectral tail admits a rigorous stopping
rule for every width. In particular, increasing the number of retained
levels keeps reducing the spectral tail, even where continuing the
factorial-free power series would increase its error.

\medskip
\noindent\textbf{Use of computational tools.}
OpenAI's ChatGPT assisted in deriving the truncation formulas, checking numerical examples, preparing the figure and drafting
the text. The calculations used Python.

\end{document}